\documentclass{article}

\usepackage[T1]{fontenc}
\usepackage[utf8]{inputenc}
\usepackage{amsmath,amssymb,amsthm,mathtools,mathrsfs}
\usepackage{microtype}
\usepackage{enumitem}
\usepackage{needspace}
\usepackage{url}
\usepackage[hidelinks]{hyperref}
\usepackage[preprint]{icml2026}

\newtheorem{theorem}{Theorem}
\newtheorem{lemma}{Lemma}
\newtheorem{proposition}{Proposition}
\theoremstyle{definition}

\theoremstyle{remark}

\newcommand{\R}{\mathbb{R}}
\newcommand{\E}{\mathbb{E}}
\DeclareMathOperator{\Lip}{Lip}

\setlist[enumerate]{leftmargin=*,topsep=4pt,itemsep=2pt,parsep=0pt}
\setlist[itemize]{leftmargin=*,topsep=4pt,itemsep=2pt,parsep=0pt}
\AtBeginDocument{%
  \setlength{\abovedisplayskip}{7pt plus 2pt minus 2pt}%
  \setlength{\belowdisplayskip}{7pt plus 2pt minus 2pt}%
  \setlength{\abovedisplayshortskip}{3pt plus 2pt}%
  \setlength{\belowdisplayshortskip}{5pt plus 2pt minus 2pt}%
}
\icmltitlerunning{Large Initial Gaps in Weakly Convex Optimization}
\makeatother
\hypersetup{
  pdftitle={Large Initial Gaps in Weakly Convex Optimization},
  pdfauthor={Kang Liu}
}

\begin{document}
\twocolumn[
\icmltitle{Large Initial Gaps in Weakly Convex Optimization}

\begin{icmlauthorlist}
\icmlauthor{Kang Liu}{xjtu,cfar}
\icmlauthor{Quanen Wu}{polyu}
\end{icmlauthorlist}

\icmlaffiliation{xjtu}{School of Future Technology,
Xi'an Jiaotong University, Xi'an, China}
\icmlaffiliation{cfar}{Centre for Frontier AI Research (CFAR),
A*STAR, Singapore}
\icmlaffiliation{polyu}{Department of Applied Mathematics,
The Hong Kong Polytechnic University, Hung Hom, Hong Kong.
Email: \texttt{mathwqe@163.com}}

\icmlcorrespondingauthor{Kang Liu}{kanyo@foxmail.com}

\vskip 0.2in
]
\printAffiliationsAndNotice{}

\begin{abstract}
We study how the initial objective gap affects the query complexity of finding approximate stationary points of nonsmooth weakly convex functions. The gap is the difference between the initial function value and the global infimum, and stationarity is measured by the gradient of the Moreau envelope. Over an explicit range of initial gaps, we establish a high-dimensional round lower bound matching the standard subgradient upper bound. At fixed regularity parameters and target accuracy, this bound grows linearly with the gap, even for randomized algorithms making multiple simultaneous queries per round. In fixed dimensions, we construct a deterministic algorithm using only function values whose query complexity depends polylogarithmically on the gap. These results clarify the role of dimension in determining whether linear dependence on the initial objective gap is unavoidable.
\end{abstract}

\section{Introduction}
\label{sec:introduction}

Consider a function $f:\mathbb R^d\to\mathbb R$. We call $f$ $\rho$-weakly convex if $x\mapsto f(x)+(\rho/2)\|x\|^2$ is convex, where $d$ is the dimension, $\rho>0$, and $\|\cdot\|$ denotes the Euclidean norm. First-order algorithms seek approximate stationary points by iteratively querying function values and subgradients. For weakly convex functions with Lipschitz constant at most $G$, the standard subgradient method finds an $\varepsilon$-approximate stationary point, measured by the Moreau envelope, with a fixed success probability using at most $O(\rho G^2\Delta/\varepsilon^4)$ queries \citep{DavisDrusvyatskiy2018}. Here, $\varepsilon>0$ is the target accuracy, and $\Delta>0$ bounds the difference between the initial function value and the global infimum. Thus, a larger initial objective gap increases this query complexity upper bound. A basic question is whether finding an approximate stationary point indeed requires a query cost proportional to the initial objective gap.

Previous work \citet{LiPan2026v1} proved a matching deterministic query lower bound for $\Delta\le G^2/\rho$. \citet{Liu2026} further studied randomized parallel algorithms and showed that, when $\Delta\le G^4/(\rho\varepsilon^2)$ and the dimension is sufficiently large, even polynomially many simultaneous queries per round leave the required number of rounds of the same order as the standard subgradient bound. We consider larger initial objective gaps and ask how far this linear dependence persists and whether alternative search methods can reduce this cost when the dimension is fixed.

\paragraph{Problem formulation.}
We take the initial point to be the origin. For $G,\rho,\Delta>0$, let $\mathcal F_d(G,\rho,\Delta)$ denote the class of $\rho$-weakly convex functions satisfying
\[
\begin{gathered}
|f(x)-f(y)|\le G\|x-y\|~~\text{for all }x,y\in\mathbb R^d,\\
f(0)-\inf_{x\in\mathbb R^d}f(x)\le\Delta.
\end{gathered}
\]
We measure approximate stationarity by the gradient of the Moreau envelope, defined by
\[
f_{1/(2\rho)}(x)
:=\min_{y\in\mathbb R^d}
\bigl\{f(y)+\rho\|y-x\|^2\bigr\}.
\]
The goal is to find a point satisfying $\|\nabla f_{1/(2\rho)}(x)\|\le\varepsilon$. This condition guarantees that some point within distance $\varepsilon/(2\rho)$ of $x$ has a subgradient of norm at most $\varepsilon$.

The algorithm accesses the function through an oracle. Each query at $x$ returns the exact function value $f(x)$ and the entire subdifferential $\partial f(x)$, namely, all subgradients at that point. We write $\mathcal O_f(x):=(f(x),\partial f(x))$ for this oracle reply. Given an integer $P\ge1$, the algorithm may query at most $P$ points simultaneously in each round. These points may depend only on its internal randomness and the replies from previous rounds. The next batch of queries can be selected only after the current replies have been received. Thus, the total query count measures the number of oracle calls, whereas the round count measures the number of batches that must be executed sequentially; $P=1$ corresponds to sequential queries.

Fix a success probability $p\in(1/2,1)$. We study the minimum number of query rounds needed to return a point satisfying the above condition with probability at least $p$ on every $f\in\mathcal F_d(G,\rho,\Delta)$. The probability is taken only over the algorithm's internal randomness, and the round bound must hold for every execution. Query points, output points, and computation between rounds are unrestricted. Hidden constants in the high-dimensional complexity bounds below may depend on the fixed value of $p$.

\paragraph{Main contributions.}
Our contributions consist of a hard instance construction and a function-value search algorithm, together with the complexity bounds they establish. 
\begin{enumerate}
\item \textbf{Optimal round complexity for large initial gaps.}
For universal constants $c_0,c_1>0$, suppose $0<\varepsilon\le c_0G$ and
\[
\frac{G^2}{\rho}\le\Delta
\le\frac{G^2}{\rho}
\exp\!\left(c_1\frac{G^2}{\varepsilon^2}\right).
\]
For every finite parallel query budget $P$, the optimal round complexity in a sufficiently large dimension is $\Theta(\rho G^2\Delta/\varepsilon^4)$, matching the standard subgradient rate even under randomization and parallel queries. We provide an explicit sufficient dimension bound. The construction uses nested coordinate sets to control subgradient norms as the initial objective gap increases.

\item \textbf{Polylogarithmic gap dependence in fixed dimensions.}
For each fixed $d\ge2$ and $0<\varepsilon<G$, we construct a deterministic algorithm using only function values with total query complexity
\[
O_d\!\left(
\left(\frac G\varepsilon\right)^{d-1}
\left[1+\log\left(1+\frac{\rho\Delta}{\varepsilon^2}\right)\right]^d
\right),
\]
where the hidden constant depends only on $d$ and $\log$ denotes the natural logarithm. The algorithm shrinks a search box and uses a boundary function-value condition to certify Moreau envelope stationarity at termination.
\end{enumerate}
\section{Related Work}
\label{sec:related-work}

First-order theory for weakly convex optimization developed from stationarity convergence \citep{DuchiRuan2018} to the Moreau-envelope query bound $O(\rho G^2\Delta/\varepsilon^4)$ \citep{DavisDrusvyatskiy2018} and a broader stochastic model-based framework \citep{DavisDrusvyatskiy2019}. In their initial manuscript, \citet{LiPan2026v1} established a matching deterministic lower bound for $\Delta\le G^2/\rho$, under an oracle returning exact function values and entire subdifferentials.

The effects of parallelism and randomization have been studied through parallel-oracle bounds in convex optimization \citep{Nemirovski1994,DiakonikolasGuzman2020} and hidden-direction constructions in smooth nonconvex optimization \citep{CarmonEtAl2020}. For weakly convex functions, \citet{Liu2026} established a matching randomized parallel round lower bound for $\Delta\le G^4/(\rho\varepsilon^2)$ in sufficiently high dimensions, even with polynomially many queries per round. Fixing the dimension permits different search strategies. Function values enable logarithmic stationary-point query complexity in one-dimensional smooth optimization \citep{ChewiEtAl2023}, while gradient flow trapping reduces search regions in higher dimensions \citep{BubeckMikulincer2020}. \citet{HollenderZampetakis2025} developed this framework into a function-value search method for unconstrained smooth optimization.

Our construction uses nested coordinate sets to extend randomized parallel lower bounds to an exponential range of initial objective gaps, with an explicit sufficient dimension bound. We also adapt function-value spatial search to nonsmooth weakly convex functions, obtaining polylogarithmic gap dependence in fixed dimensions under the Moreau envelope stationarity criterion. We regard the second version of \citet{LiPan2026v2} as concurrent work; our results were obtained independently during the same period. The two works overlap in establishing a matching randomized sequential lower bound over an exponential gap range, corresponding to the case $P=1$ of our high-dimensional result.

\section{A Hard Construction for Large Initial Gaps}
\label{sec:construction}

To obtain a round lower bound proportional to the initial objective gap, we need a construction in which a larger gap requires more coordinate information before an approximate stationary point can be found. We connect $K$ copies of a base function with size parameter $N$. Here, $N$ controls the size of each copy and the lower bound on subgradient norms, while $K$ controls the initial gap. Each copy contributes a number of coordinate groups proportional to $N^2$, giving a total proportional to $KN^2$.

We first work with Lipschitz and weak convexity parameters bounded by universal constants. The task is to increase $K$ while preserving these bounds, the coordinate dependence of oracle replies, and the subgradient norm lower bound. The main difficulty is that convex combinations of subgradients from active components can have small norms even when the individual subgradients do not. We design the coupling between copies to control this effect.
\subsection{The Base Function and Its Two Key Properties}

We use the base function $h$ from \citet{Liu2026}, whose formula is given below. We need its coordinate dependence to control oracle information and its subgradient norm bound to support the stationarity analysis.

Fix an integer $N\ge120$, and let $m:=\lfloor N/12\rfloor$ and $a:=1/(8N^2)$. Partition the $mN$ variables into $m$ coordinate blocks of size $N$:
\(
u=(u^{(1)},\ldots,u^{(m)}),
~
u^{(r)}=(u_1^{(r)},\ldots,u_N^{(r)})\in\R^N.
\)
Here, $r$ identifies the block and $j$ identifies a coordinate within it. The parameter $N$ determines both the block size and the subgradient norm lower bound below.

To describe the coordinate dependence of oracle replies, let $\ell_0:=\lfloor3N/16\rfloor$ and $J:=(m-1)\ell_0$, and assign coordinate $(r,j)$ the index $\ell(r,j):=(r-1)\ell_0+j-1$. Coordinates with the same index form a group. Let $Q_tu$ retain the coordinates with indices at most $t$ and set the remaining coordinates to zero. The indices range from $0$ to $J+N-1$. Write $R_0:=2m/N$ and $h_0:=h(0)$.

\begin{lemma}[Properties of the base function]
\label{lem:base}
The function $h$ is $3/4$-weakly convex and has Lipschitz constant less than $1/2$, with
\(
\inf h=-R_0,
h_0=\frac2N\left(\frac{13}{16}-\frac1{16N}\right).
\)
Every subgradient is coordinatewise nonpositive. Moreover:
\begin{enumerate}
\item If $h(u)>-R_0$, then every $g\in\partial h(u)$ satisfies $\|g\|\ge1/(4\sqrt N)$. If $h(u)=-R_0$, then $u_j^{(r)}\ge6/N$ for every coordinate.
\item For $0\le t\le J+N-1$, if $|u_j^{(r)}|\le a$ whenever $\ell(r,j)\ge t$, then
\(
h(u)=h(Q_tu),
\partial h(u)=\partial h(Q_tu),
\)
and these subgradients vanish on coordinates with indices greater than $t$.
\end{enumerate}
\end{lemma}

The proof is given in Appendix~\ref{app:base}. We call the second property \emph{exact coordinate locality}: under the stated condition, discarding coordinates after group $t$ preserves the entire oracle reply.

\paragraph{Explicit form of the base function.}
Let $c_j:=1+(N-j)/(16N)$ and define
\[
q(s):=
\begin{cases}
0,&s\le0,\\
3s^2-2s^3,&0<s<1,\\
1,&s\ge1.
\end{cases}
\]
For $v\in\R^N$, let
\[
\begin{aligned}
\phi(v)&:=\max\left\{0,\max_{1\le j\le N}\left(c_j-\frac N8v_j\right)\right\},\\
\psi(v)&:=\frac1N\sum_{j=1}^N q\!\left(\frac N4(v_j-2a)\right).
\end{aligned}
\]
The decreasing intercepts $c_j$ distinguish the coordinates in $\phi$. The function $\psi$ averages $N$ values in $[0,1]$. When $|v_j|\le a$, the corresponding summand and its derivative are both zero, so small coordinates do not affect this term.

Let $\theta_0:=1$ and $\theta_r:=\psi(u^{(r)})$, and define
\[
\begin{aligned}
\sigma_r(u)&:=\phi(u^{(r)})+\theta_{r-1}-\frac54,\\
h(u)&:=\frac2N\left(\|[\sigma(u)]_+\|-\sum_{r=1}^m\theta_r\right),
\end{aligned}
\]
where $\sigma(u):=(\sigma_1(u),\ldots,\sigma_m(u))$, and $[w]_+$ replaces the negative coordinates of $w$ by zero. The term $\theta_{r-1}$ couples block $r$ to its predecessor. Increasing $\theta_{r-1}$ raises $\sigma_r(u)$, which can be offset by reducing $\phi(u^{(r)})$ through changes in block $r$.

\subsection{Connecting Multiple Base Functions}

The base function has a bounded initial objective gap. To enlarge this gap while retaining the required coordinate dependence, fix an integer $K\ge1$ and consider $K$ copies:
\[
z=(z^{(0)},\ldots,z^{(K-1)}),
~~z^{(i)}\in\R^{mN}.
\]
The total number of coordinates is $d_K:=KmN$. We call $h(z^{(i)})$ the $i$th \emph{base component}. Each $z^{(i)}$ consists of $m$ coordinate blocks of size $N$, so a coordinate is identified by a triple $(i,r,j)$.

A direct maximum $\max_i\{h(z^{(i)})-i\}$ does not suffice. Set the zeroth base function at its minimum and all other variables to zero. Since $-R_0>h_0-1$, the zeroth branch uniquely determines the maximum, and the combined function already has a zero subgradient. Thus, a stationary point can occur before the later base components are explored.

We therefore introduce connecting terms that allow earlier branches to continue decreasing after their base functions reach the minimum. These terms use the terminal coordinate blocks. Define
\[
\begin{gathered}
e:=\left(0,\ldots,0,\frac{\mathbf{1}_N}{\sqrt N}\right)\in\R^{mN},\\
s_i(z):=\langle e,z^{(i)}\rangle,
~~s_\star:=\frac1{\sqrt N},
\end{gathered}
\]
where $\mathbf{1}_N$ is the all-ones vector. Thus, $s_i$ is the sum of the last $N$ coordinates of $z^{(i)}$, divided by $\sqrt N$.

If the terminal coordinates have absolute value at most $a$, then $s_i\le\sqrt N a<s_\star$. If the base function is minimized, Lemma~\ref{lem:base} gives $s_i\ge6/\sqrt N$. Hence the displacement $(s_i-s_\star)_+$ vanishes when the terminal coordinates are small and is strictly positive when the base function is minimized, where $(t)_+:=\max\{t,0\}$.

To combine these displacements without increasing the Lipschitz bound with their number, we take their Euclidean norm and apply a quadratic--linear function. Set $\gamma:=1/8$, $\kappa:=1/20$, and $b:=\gamma^2/(2\kappa)=5/32$, and define
\[
\chi(t):=
\begin{cases}
\kappa t^2/2,&0\le t\le\gamma/\kappa,\\
\gamma t-b,&t\ge\gamma/\kappa.
\end{cases}
\]
The pieces have the same value and derivative at their junction. The parameter $\gamma$ bounds the slope, while $\kappa$ controls the curvature. For $0\le i\le K-2$, define
\[
\begin{aligned}
r_i(z):=\left(\sum_{j=i}^{K-2}(s_j(z)-s_\star)_+^2\right)^{1/2},
H_i(z):=\chi(r_i(z)),
\end{aligned}
\]
and set $r_{K-1}:=H_{K-1}:=0$.

The coordinate sets $\{i,\ldots,K-2\}$ used by the connecting terms are nested: passing from $H_i$ to $H_{i+1}$ removes only the displacement of component $i$. This nesting will control convex combinations of their gradients.

Define
\[
\begin{aligned}
B_i(z):=h(z^{(i)})-i-H_i(z),
C_K(z):=\max_{0\le i<K}B_i(z),
\end{aligned}
\]
\[
\begin{aligned}
F_K(z):=C_K(z)+\pi(z),
\pi(z):=\frac14\|[-z-2a\mathbf{1}_{d_K}]_+\|.
\end{aligned}
\]
Each $B_i$ is called a \emph{branch}. The shifts $-i$ set different function-value levels, and the terms $-H_i$ allow earlier branches to continue decreasing. The last branch has no connecting term and provides a finite lower bound.

The penalty $\pi$ handles negative coordinates. It vanishes when every coordinate is at least $-2a$; otherwise, its gradient has norm $1/4$. This supplies a subgradient norm bound in the region where the penalty is positive.

\begin{proposition}[Function parameters and initial objective gap]
\label{prop:parameters}
For every $K\ge1$, the function $F_K$ is $4/5$-weakly convex, has Lipschitz constant less than $7/8$, and has only coordinatewise nonpositive subgradients. Let $R_K:=R_0+K-1$. Then
\[
\begin{gathered}
\inf F_K=-R_K,
~~F_K(0)=h_0,\\
F_K(0)-\inf F_K=K-1+R_0+h_0.
\end{gathered}
\]
If $F_K(z)=-R_K$, every coordinate in the terminal block of the last base component is at least $6/N$.
\end{proposition}

\begin{proof}
For any vector $v$,
\[
\chi(\|[v]_+\|)
=\max_{\substack{w\ge0\\\|w\|\le\gamma}}
\left\{\langle w,v\rangle-\frac{\|w\|^2}{2\kappa}\right\}.
\]
This representation proves convexity. The unique maximizer is the Euclidean projection of $\kappa v$ onto $\{w\ge0:\|w\|\le\gamma\}$ and equals the gradient with respect to $v$. Nonexpansiveness of the projection, together with the orthonormal terminal-block directions, shows that each $H_i$ is convex and differentiable, with
\[
\begin{aligned}
\|\nabla H_i(z)\|&\le\gamma,\\
\|\nabla H_i(z)-\nabla H_i(y)\|&\le\kappa\|z-y\|.
\end{aligned}
\]
These bounds are independent of the number of terminal displacements in $H_i$.

Each branch $B_i$ has weak convexity parameter at most $3/4+\kappa=4/5$ and Lipschitz constant less than $1/2+\gamma=5/8$. Taking their maximum preserves these bounds. Adding the convex, $1/4$-Lipschitz function $\pi$ gives the asserted bounds for $F_K$. Subgradients of the base functions, gradients of $-H_i$, and subgradients of $\pi$ are all coordinatewise nonpositive, so the same holds for $F_K$.

The last branch gives
\[
F_K(z)\ge B_{K-1}(z)
=h(z^{(K-1)})-(K-1)\ge-R_K.
\]
To attain this bound, first set every coordinate to $17/(2N)$. Then each base function has value $-R_0$ and $\pi=0$. If $K\ge2$, further increase the last $N$ coordinates of $z^{(K-2)}$. Every $H_i$ with $i\le K-2$ contains this terminal displacement, so these terms can simultaneously be made at least $K-1$. The base functions remain at their minima, all branches are at most $-R_K$, and the last branch equals $-R_K$. For $K=1$, a minimizer of the base function suffices.

At the origin, all connecting terms and the penalty vanish, and the zeroth branch attains the maximum. Hence $F_K(0)=h_0$. If $F_K(z)=-R_K$, the last base function must attain its minimum, and Lemma~\ref{lem:base} gives the claim about its terminal coordinates.
\end{proof}

For fixed $N$, increasing $K$ therefore enlarges the initial gap linearly while leaving the Lipschitz and weak convexity bounds unchanged.

\subsection{Controlling Convex Combinations of Active Subgradients}

We next bound the subgradient norm whenever $F_K$ is above its minimum. A branch $B_i$ is \emph{active} at $z$ if $B_i(z)=C_K(z)$. Subgradients of $C_K$ are convex combinations of subgradients of active branches: weighted sums with nonnegative weights summing to one.

Large norms for individual subgradients do not guarantee a large norm for their convex combination. For example, the average of $s$ mutually orthogonal unit vectors has norm $1/\sqrt s$. We use the nested structure of the connecting terms to control this loss.

\begin{lemma}[Weighted sums of nested vectors]
\label{lem:nested}
Let $v_1,\ldots,v_s$ be nonzero vectors such that each $v_{i+1}$ is obtained from $v_i$ by setting an initial segment of coordinates to zero and leaving the remaining coordinates unchanged. Write $r_i:=\|v_i\|$ and $u_i:=v_i/r_i$. After merging identical vectors, suppose $r_1>\cdots>r_s>0$. For nonnegative weights $\lambda_i$, let $\tau:=\sum_i\lambda_i$. Then
\[
\begin{gathered}
\left\|\sum_{i=1}^s\lambda_i u_i\right\|^2\ge\frac{\tau^2}{S},\\
S:=1+\sum_{i=1}^{s-1}\frac{r_i-r_{i+1}}{r_i+r_{i+1}}
\le1+\frac12\log\frac{r_1}{r_s}.
\end{gathered}
\]
For $s=1$, set $S:=1$.
\end{lemma}

\begin{proof}
We construct a vector $w$ whose inner product with every $u_i$ equals one, so its inner product with their weighted sum depends only on the total weight. By nesting, the vectors $v_i-v_{i+1}$ and $v_s$ have disjoint supports and are mutually orthogonal. Define
\[
w:=\sum_{i=1}^{s-1}\frac{v_i-v_{i+1}}{r_i+r_{i+1}}+\frac{v_s}{r_s}.
\]
Since $\|v_i-v_{i+1}\|^2=r_i^2-r_{i+1}^2$, we have $\|w\|^2=S$. A direct calculation gives $\langle w,u_i\rangle=1$ for every $i$. Thus,
\[
\tau^2=\left\langle w,\sum_i\lambda_i u_i\right\rangle^2
\le S\left\|\sum_i\lambda_i u_i\right\|^2.
\]
Finally, summing
\[
\frac{r_i-r_{i+1}}{r_i+r_{i+1}}
\le\frac12\log\frac{r_i}{r_{i+1}}
\]
over adjacent radii gives the logarithmic upper bound.
\end{proof}

The estimate depends logarithmically on the ratio of vector lengths. We next apply it to the connecting terms, treating the active branch with the largest index separately.

\begin{proposition}[Subgradient bound above the minimum]
\label{prop:subgradient}
If $F_K(z)>-R_K$, then every $g\in\partial F_K(z)$ satisfies
\[
\|g\|\ge\left[16N+64\left(1+\frac12\log(2K)\right)\right]^{-1/2}.
\]
In particular, if $\log K\le2N$, then $\|g\|\ge1/(9\sqrt N)$.
\end{proposition}

\begin{proof}
If $\pi(z)>0$, its gradient has norm $1/4$. All other subgradient contributions are coordinatewise nonpositive, so adding them cannot reduce the norm. It remains to consider points whose coordinates are all at least $-2a$, where $\pi(z)=0$.

Since the base function is nonincreasing in each coordinate,
\[
\begin{gathered}
-R_0\le h(z^{(i)})\le u_\star,\\
u_\star:=h(-2a\mathbf{1}_{mN})=h_0+\frac a2<\frac14.
\end{gathered}
\]
Let $j$ be the largest active index. For every active index $i<j$, equality of the branch values gives
\[
\begin{aligned}
H_i(z)-H_j(z)
&=(j-i)+h(z^{(i)})-h(z^{(j)})\\
&\ge1-R_0-u_\star>\frac12.
\end{aligned}
\]
Since $\chi(\gamma/\kappa)=b<1/2$, these $H_i$ lie in the linear part of $\chi$, and their gradients have norm $\gamma$. Their unit directions arise from nested truncations of the same vector of terminal displacements.

Moreover, $C_K(z)>-R_K$ implies, for these indices,
\[
\frac12<H_i(z)<R_K+u_\star<K-\frac12.
\]
In the linear part, $r_i=(H_i+b)/\gamma$, so $4<r_i<8K$. The ratio of the largest to the smallest of these radii is less than $2K$. Hence the constant in Lemma~\ref{lem:nested} is at most $S_K:=1+\frac12\log(2K)$.

The connecting term of branch $j$ need not lie in the linear part. Set $\beta_0:=1/(4\sqrt N)$. If $h(z^{(j)})>-R_0$, Lemma~\ref{lem:base} bounds every subgradient norm of this base function below by $\beta_0$. Adding the coordinatewise nonpositive contribution of $-H_j$ preserves this bound. If $h(z^{(j)})=-R_0$ and $j<K-1$, then $s_j-s_\star\ge5/\sqrt N$, and therefore
\[
\|\nabla H_j(z)\|
\ge\min\left\{\gamma,\frac{5\kappa}{\sqrt N}\right\}
=\beta_0.
\]
If $j=K-1$ and the base function is at its minimum, this active branch has value $-R_K$, contradicting the hypothesis. Thus every subgradient of branch $j$ has norm at least $\beta_0$.

If only one branch is active, this bound proves the claim. Otherwise, in a representation of $g$, let $\alpha\in[0,1]$ be the weight of branch $j$. The remaining active weights sum to $1-\alpha$. By Lemma~\ref{lem:nested}, their weighted contribution from the terms $-H_i$ has norm at least $\gamma(1-\alpha)/\sqrt{S_K}$. All contributions are coordinatewise nonpositive, so their pairwise inner products are nonnegative. Hence
\[
\begin{aligned}
\|g\|^2
&\ge\frac{\gamma^2(1-\alpha)^2}{S_K}+\alpha^2\beta_0^2\\
&\ge\frac1{\beta_0^{-2}+S_K\gamma^{-2}}.
\end{aligned}
\]
Substituting $\gamma=1/8$ and $\beta_0=1/(4\sqrt N)$ proves the first claim. On the boundary where $\pi$ may be nondifferentiable, its subgradients are still coordinatewise nonpositive and cannot reduce the norm.

Finally, if $\log K\le2N$ and $N\ge120$, then $16N+64+32\log(2K)<81N$, giving $\|g\|\ge1/(9\sqrt N)$.
\end{proof}

The condition $K\le e^{2N}$ therefore permits an exponentially large initial gap while retaining the subgradient norm bound $1/(9\sqrt N)$.

\subsection{Coordinate Dependence of the Combined Function}

The connecting terms involve terminal coordinates from several base components. To establish coordinate locality for $F_K$, we extend the ordering for $h$ and place each component's terminal block in its final coordinate group.

Within each component, retain the original groups $0,\ldots,J-1$ and merge all coordinates with original indices at least $J$ into group $J$. This group contains the entire terminal block. Order the resulting groups by base component, defining
\[
\ell_K(i,r,j):=i(J+1)+\min\{\ell(r,j),J\}.
\]
Each base component has $J+1$ coordinate groups, for a total of $K(J+1)$. Let $H_K:=K(J+1)-1$, so the indices range from $0$ to $H_K$. Let $\Pi_tz$ retain coordinates with group indices at most $t$ and set the remaining coordinates to zero.

\begin{lemma}[Exact coordinate locality of the combined function]
\label{lem:locality}
For every integer $0\le t\le H_K$, if $|z_{i,r,j}|\le a$ whenever $\ell_K(i,r,j)\ge t$, then
\[
F_K(z)=F_K(\Pi_tz),
~~
\partial F_K(z)=\partial F_K(\Pi_tz).
\]
These subgradients vanish on coordinates with group indices greater than $t$.
\end{lemma}

\begin{proof}
Suppose group $t$ belongs to base component $i$. All earlier components are retained in full, and all later components are deleted. By assumption, the terminal coordinates of component $i$ and all later components are small. Their positive displacements therefore vanish, and in particular $H_i(z)=0$.

The current branch satisfies $B_i(z)\ge-R_0-i$. For every later component $j>i$, all coordinates exceed $-2a$. Coordinatewise monotonicity and the bound $h(-2a\mathbf{1}_{mN})<1/4$ give $h(z^{(j)})<1/4$. Since $R_0\le1/6$,
\[
B_j(z)<\frac14-j<-R_0-i\le B_i(z),
\]
so no later branch is active. In the connecting terms of earlier branches, all deleted terminal displacements vanish, leaving only dependence on retained coordinates.

For the current base function, apply Lemma~\ref{lem:base} if group $J$ has not yet been reached. If it has, all coordinates of this base function are retained. The penalty is also unaffected because the deleted coordinates exceed $-2a$.

Appendix~\ref{app:base} proves the base-function locality identity with $a$ replaced by $3a/2$ and strict inequalities. The branch comparisons above and the vanishing of the deleted connecting and penalty terms also hold under this relaxed condition. Hence $F_K=F_K\circ\Pi_t$ on neighborhoods of both $z$ and $\Pi_tz$. This proves equality of the function values and entire subdifferentials, together with the stated support restriction.
\end{proof}

The construction combines exact coordinate locality with an initial gap of $K-1+R_0+h_0$ and $K(J+1)$ coordinate groups, where
\[
\frac{KN^2}{288}\le K(J+1)\le KN^2.
\]
For $K\le e^{2N}$, every subgradient at a point above the minimum has norm at least $1/(9\sqrt N)$. Thus, for fixed $N$, the gap and the number of groups grow linearly with $K$, while the stated Lipschitz, weak convexity, and subgradient bounds remain uniform throughout this range.
\section{Randomized Parallel Round Lower Bounds}
\label{sec:rounds}

Section~\ref{sec:construction} shows that, when coordinates from group $t$ onward are small, oracle replies depend only on groups up to $t$. To use this property against arbitrary algorithms, the coordinate directions must be hidden; otherwise, an algorithm could query later groups directly. We use a random orthogonal embedding to hide these directions and a radial term to handle distant queries. We then relate the construction to Moreau envelope stationarity and bound the information available after each parallel round.

\subsection{Hiding Coordinate Directions and Handling Distant Queries}

Retain the parameters from Section~\ref{sec:construction}, assume $N\ge120$ and $\log K\le2N$, and write $R:=R_K$ and $\beta:=1/(9\sqrt N)$. The function $F_K$ has $d_K=KmN$ coordinates and minimum $-R$. Whenever $F_K(z)>-R$, every subgradient has norm at least $\beta$.

Let $D\ge d_K$ be the ambient dimension, and take $U\in\R^{D\times d_K}$ with $U^\top U=I_{d_K}$. The columns of $U$ are orthonormal and specify the directions corresponding to the original coordinates. In the embedded function $F_K(U^\top x)$, the algorithm queries $x\in\R^D$, while the function uses the projected coordinates $U^\top x$.

We will choose $U$ randomly. A query of arbitrarily large norm can nevertheless have large projections onto hidden directions. To control such queries, define
\[
\begin{gathered}
A:=R+96(R+1)\sqrt N,
~~B:=16(A+1),\\
f_U(x):=\max\{F_K(U^\top x),\|x\|-A\}.
\end{gathered}
\]
The radial term $\|x\|-A$ depends only on the distance to the origin and strictly dominates sufficiently far away. Oracle replies there are therefore independent of $U$. The radius $B$ separates the region where we control random projections from the region where the radial term determines the reply.

Where the two branches agree, their subgradients may combine and partially cancel. We control this effect using
\[
\langle g,z\rangle\ge F_K(z)-(R+1),
~~g\in\partial F_K(z).
\]
Appendix~\ref{app:inner-product} proves this estimate by treating the base functions, connecting terms, and penalty separately. Since $F_K(z)\ge-R$, it implies $\langle g,z\rangle\ge-(2R+1)$, bounding the inward component of $g$ relative to the outward radial direction.

\begin{lemma}[Role of the radial term]
\label{lem:radial}
The function $f_U$ is $4/5$-weakly convex and $1$-Lipschitz, with $\inf f_U=-R$ and $f_U(0)-\inf f_U=R+h_0$. Moreover:
\begin{enumerate}
\item If $\|x\|\ge8(A+1)$, then
\[
\mathcal O_{f_U}(x)
=\left(\|x\|-A,\left\{\frac{x}{\|x\|}\right\}\right),
\]
which is independent of $U$.
\item If $F_K(U^\top x)>-R$, then every $v\in\partial f_U(x)$ satisfies $\|v\|\ge\beta/2$.
\end{enumerate}
\end{lemma}

\begin{proof}
The first branch has Lipschitz constant less than $7/8$ and weak convexity parameter at most $4/5$. The radial term is convex and $1$-Lipschitz. Their maximum therefore has the claimed bounds.

Since $F_K(0)=h_0<1$,
\[
F_K(U^\top x)\le h_0+\frac78\|x\|.
\]
For $\|x\|\ge8(A+1)$, this is strictly less than $\|x\|-A$, so only the radial branch is active.

Now suppose that the two branches agree. Then $\|x\|\ge A-R$, and the inner-product estimate gives, for every $g\in\partial F_K(U^\top x)$,
\[
\left\langle Ug,\frac{x}{\|x\|}\right\rangle
\ge-\frac{2R+1}{A-R}\ge-\frac\beta4.
\]
If $F_K(U^\top x)>-R$, then $\|g\|\ge\beta$. Write $n:=x/\|x\|$. Every mixed subgradient has the form $\alpha Ug+(1-\alpha)n$ for some $\alpha\in[0,1]$, and
\[
\begin{aligned}
\|\alpha Ug+(1-\alpha)n\|^2
&\ge\frac34\bigl(\alpha^2\|g\|^2+(1-\alpha)^2\bigr)\\
&\ge\frac{3\|g\|^2}{4(1+\|g\|^2)}
\ge\frac38\beta^2.
\end{aligned}
\]
The last inequality uses $\|g\|<1$. Thus every mixed subgradient has norm at least $\beta/2$. This bound also holds when only one branch is active.

Finally, $f_U(x)\ge\|x\|-A$, so $f_U$ tends to infinity as $\|x\|$ tends to infinity and attains its minimum. If $F_K(U^\top x)>-R$ at a minimizer, the subgradient bound would exclude a zero subgradient. If $F_K(U^\top x)=-R$ but the radial branch were strictly larger, the only subgradient would be the nonzero radial gradient. Hence the minimum is $-R$. At the origin, the first branch equals $h_0$ and the radial term equals $-A$, giving the initial gap $R+h_0$.
\end{proof}

\subsection{From Hidden Coordinates to Moreau Stationarity}

Lemma~\ref{lem:radial} bounds ordinary subgradients, whereas our success criterion uses the Moreau envelope gradient. The proximal point connects these quantities. Define
\[
(f_U)_{1/2}(x)
:=\min_{y\in\R^D}\{f_U(y)+\|y-x\|^2\}.
\]
Its unique minimizer $y$ is the proximal point of $x$, and
\[
\nabla(f_U)_{1/2}(x)=2(x-y)\in\partial f_U(y).
\]
A small envelope gradient therefore requires a nearby point with a small subgradient.

\begin{lemma}[The final coordinate block and approximate stationarity]
\label{lem:moreau}
Suppose that $\|x\|\le B$ and every coordinate of $U^\top x$ in the terminal block of the last base component has absolute value at most $a$. Then $\|\nabla(f_U)_{1/2}(x)\|>1/(36\sqrt N)$. If $\|x\|>B$, then $\|\nabla(f_U)_{1/2}(x)\|=1$.
\end{lemma}

\begin{proof}
First suppose that $\|x\|\le B$ and that $v:=\nabla(f_U)_{1/2}(x)$ satisfies $\|v\|\le\beta/4$. Its proximal point is $y=x-v/2$. Since $U$ has orthonormal columns, displacement in the terminal-block direction is at most $\|y-x\|$. Thus,
\[
\left\langle e,(U^\top y)^{(K-1)}\right\rangle
\le\sqrt N a+\frac{\|v\|}{2}<\frac1{\sqrt N},
\]
where $e$ is the terminal-block unit vector from Section~\ref{sec:construction}. If $F_K(U^\top y)=-R$, Proposition~\ref{prop:parameters} requires every coordinate in that block to be at least $6/N$, giving a normalized coordinate sum of at least $6/\sqrt N$. Hence $F_K(U^\top y)>-R$.

Lemma~\ref{lem:radial} now gives a subgradient norm lower bound of $\beta/2$ at $y$, contradicting $v\in\partial f_U(y)$ and $\|v\|\le\beta/4$.

If $\|x\|>B$, set $y:=x-x/(2\|x\|)$. Since $\|y\|=\|x\|-1/2>8(A+1)$, only the radial branch is active at $y$, and
\[
0\in\partial f_U(y)+2(y-x).
\]
Thus $y$ is the proximal point and $\nabla(f_U)_{1/2}(x)=x/\|x\|$.
\end{proof}

The lemma reduces the stationarity analysis to controlling projections onto the final terminal block: small projections exclude successful outputs inside the ball, while outputs outside the ball are excluded by the radial term.

\subsection{Information Revealed by Each Parallel Round}

Choose $U$ from the rotation-invariant distribution on matrices with orthonormal columns. Equivalently, select each column uniformly from the unit sphere in the orthogonal complement of the preceding columns. Let $\xi$ denote the algorithm's internal random seed, independent of $U$.

Reindex the $d_K$ coordinates from Section~\ref{sec:construction} as $1,\ldots,d_K$. Let $u_j$ be the $j$th column of $U$ and $\ell_j$ the group index of its corresponding coordinate. The $j$th coordinate of $U^\top x$ is then $\langle u_j,x\rangle$.

A bounded point chosen using known directions typically has small projections onto unknown random directions in high dimension. Actual queries, however, depend on previous oracle replies and hence on $U$. We use an auxiliary execution to make this information dependence explicit.

\paragraph{Auxiliary execution.}
Index rounds by $t=0,1,\ldots$. Compare the real execution on $f_U$ with an auxiliary execution using the same random seed. In round $t$, answer every auxiliary query with the function value and entire subdifferential of
\[
f_{U,t}(x)
:=\max\{F_K(\Pi_tU^\top x),\|x\|-A\},
\]
where $\Pi_t$ retains coordinates with group indices at most $t$.

The function $f_{U,t}$ depends only on columns with group indices at most $t$. Queries at the start of round $t$ therefore depend only on $\xi$ and columns with group indices less than $t$. Let $\mathscr F_t$ denote the information generated by these quantities. Conditional on $\mathscr F_t$, all queries in round $t$ are fixed. Their replies may additionally depend on group $t$, which can affect subsequent rounds.

\begin{proposition}[Round lower bound for the normalized function]
\label{prop:normalized}
Fix integers $P\ge1$ and $0\le T\le H_K$, and a probability parameter $0<\delta<1$. If
\[
D\ge d_K+2+\frac{2B^2}{a^2}
\log\frac{2d_K(PT+1)}{\delta},
\]
then every randomized algorithm making at most $T$ rounds and at most $P$ queries per round satisfies
\[
\Pr_{U,\xi}\!\left(
\|\nabla(f_U)_{1/2}(\widehat x)\|>\frac1{36\sqrt N}
\right)\ge1-\delta,
\]
where $\widehat x$ is its output and the probability is over both $U$ and $\xi$.
\end{proposition}

\begin{proof}
Conditional on $\mathscr F_t$, an auxiliary query $x$ is fixed, and each column with group index at least $t$ is uniformly distributed in the orthogonal complement of the known directions. This space has dimension at least $D-d_K$. The spherical projection estimate proved in Appendix~\ref{app:projection} gives
\[
\begin{aligned}
&\Pr\!\left(
\|x\|\le B,\ |\langle u_j,x\rangle|>a
\mid\mathscr F_t
\right)\\
&~~\le2\exp\!\left(
-\frac{(D-d_K-2)a^2}{2B^2}
\right).
\end{aligned}
\]

There are at most $PT$ auxiliary query points. The final output is determined by $\mathscr F_T$ and may not have been queried, so it contributes one additional point. Applying the same estimate to this output and taking a union bound over all points and their unknown directions bounds the probability of a projection violation by
\[
2d_K(PT+1)\exp\!\left(
-\frac{(D-d_K-2)a^2}{2B^2}
\right)\le\delta.
\]
Let $\mathcal E$ be the event that every auxiliary query and output inside the ball has projections of absolute value at most $a$ onto its corresponding unknown directions. Then $\Pr(\mathcal E)\ge1-\delta$.

On $\mathcal E$, the real and auxiliary executions coincide by induction. If their replies agree before round $t$, the shared seed gives identical queries in that round. For queries inside the ball, Lemma~\ref{lem:locality} ensures equality of the function values and entire subdifferentials returned by $f_U$ and $f_{U,t}$. Outside the ball, both replies are determined by the common radial term. Thus the replies continue to agree, and the final outputs coincide.

The terminal block of the last base component has group index $H_K$. Since $T\le H_K$, its directions are not included in the information determining the auxiliary output. On $\mathcal E$, an output inside the ball therefore satisfies the projection condition of Lemma~\ref{lem:moreau}, giving an envelope gradient norm greater than $1/(36\sqrt N)$. An output outside the ball has gradient norm $1$. This proves the claimed failure probability.
\end{proof}

All queries in a round use the same previous information, so newly revealed directions cannot be used successively within that round. The parallel budget $P$ increases the number of projections in the union bound and therefore enters the sufficient dimension only logarithmically.

\paragraph{From random instances to a fixed instance.}
The preceding probability averages over both $U$ and $\xi$. For each fixed algorithm, Proposition~\ref{prop:normalized} gives
\[
\E_U\!\left[
\Pr_\xi\!\left(
\|\nabla(f_U)_{1/2}(\widehat x)\|
\le\frac1{36\sqrt N}
\,\middle|\,U
\right)
\right]\le\delta.
\]
Hence there exists a fixed matrix $U_0$ for which the success probability over the algorithm's internal seed is at most $\delta$. For a prescribed success probability $p\in(1/2,1)$, take $\delta:=p/2$. The resulting hard instance may depend on the algorithm, but not on its realized random seed.

\subsection{Scaling to the Original Parameters and Matching Bounds}

The normalized construction has Lipschitz constant at most $1$ and weak convexity parameter at most $1$. We now scale it to the prescribed $G,\rho,\Delta,\varepsilon$. Define $E:=G^2/\varepsilon^2$ and $r:=\rho\Delta/G^2$. Thus, $E$ is the squared ratio of the Lipschitz bound to the target accuracy, and $r$ measures the initial objective gap relative to $G^2/\rho$.

\begin{theorem}[Randomized parallel lower bound for exponential gaps]
\label{thm:high-dimensional}
There exist universal constants $E_0,c_1,c_2>0$ with the following property. Fix a success probability $p\in(1/2,1)$ and suppose that $E\ge E_0$ and $1\le r\le\exp(c_1E)$. For every prescribed finite integer $P\ge1$, there exists a dimension $D$ such that every randomized algorithm succeeding with probability at least $p$ on $\mathcal F_D(G,\rho,\Delta)$ requires at least $c_2\rho G^2\Delta/\varepsilon^4$ query rounds, with at most $P$ queries per round. The dimension can be chosen as an integer satisfying
\[
D\le C_p(1+r)^2E^5
\log\!\bigl(P(1+r)E\bigr),
\]
where $C_p>0$ depends only on $p$.
\end{theorem}

\begin{proof}
Choose
\[
N:=\left\lfloor\frac{E}{1296}\right\rfloor,
~~K:=\lfloor r-R_0-h_0\rfloor+1,
\]
where $R_0$ and $h_0$ depend on $N$. Suitable universal choices of $E_0$ and $c_1$ ensure that
\[
\begin{gathered}
N\ge120,
~~\frac{E}{2592}\le N\le\frac{E}{1296},\\
\frac r2<K\le r+1,
~~\log K\le2N.
\end{gathered}
\]
The normalized initial gap satisfies $R_K+h_0\le r$. Here, $N$ sets the accuracy scale, while $K$ fits the initial gap to $r$. Since $J\ge N^2/288$ and $H_K\ge KJ$,
\[
H_K\ge\frac{KN^2}{288}
>\frac{rE^2}{576\cdot2592^2}.
\]

Apply Proposition~\ref{prop:normalized} with $T:=H_K$ and $\delta:=p/2$, and define
\[
f(x):=\frac{G^2}{\rho}
f_U\!\left(\frac\rho Gx\right).
\]
This function has Lipschitz constant at most $G$, weak convexity parameter at most $\rho$, and initial gap at most $(G^2/\rho)(R_K+h_0)\le\Delta$. A change of variables in the Moreau envelope gives
\[
\nabla f_{1/(2\rho)}(x)
=G\nabla(f_U)_{1/2}\!\left(\frac\rho Gx\right).
\]
Since $N\le E/1296$, we have $G/(36\sqrt N)\ge\varepsilon$. Failure at the normalized threshold therefore implies failure at accuracy $\varepsilon$ in the original problem.

One query to $f$ can be simulated by one query to $f_U$ followed by rescaling the reply, so scaling preserves the number of rounds. Proposition~\ref{prop:normalized} and the preceding averaging argument therefore give a fixed-instance lower bound equal to a universal positive constant times $rE^2=\rho G^2\Delta/\varepsilon^4$.

Finally, the construction gives $d_K\le KN^2$, $H_K+1\le KN^2$, and $B\le CK\sqrt N$ for a universal constant $C>0$. Since $a^{-2}=64N^4$, the dimension requirement in Proposition~\ref{prop:normalized} allows the choice
\[
D\le CK^2N^5\log\frac{PKN}{\delta}.
\]
Substituting $K\le r+1$, $N\le E/1296$, and $\delta=p/2$ yields the stated bound.
\end{proof}

For the matching upper bound, the standard subgradient method makes one query per round and sets $x_{t+1}:=x_t-\eta g_t$, where $g_t\in\partial f(x_t)$. After $T$ queries, it returns $x_Q$, with $Q$ uniform on $\{0,\ldots,T-1\}$. Writing $\Phi:=f_{1/(2\rho)}$, the standard analysis gives
\[
\E\|\nabla\Phi(x_Q)\|^2
\le\frac{4\Delta}{\eta T}+4\rho\eta G^2.
\]
Taking $\eta:=\sqrt{\Delta/(\rho G^2T)}$ yields
\[
\E\|\nabla\Phi(x_Q)\|^2
\le8\sqrt{\frac{\rho G^2\Delta}{T}}.
\]
Thus, if $T\ge64\rho G^2\Delta/((1-p)^2\varepsilon^4)$, Markov's inequality guarantees success probability at least $p$. The algorithm requires only subgradient queries; the envelope gradient is used to analyze its guarantee.

Consequently, throughout the parameter range of Theorem~\ref{thm:high-dimensional}, the optimal round complexity is $\Theta(\rho G^2\Delta/\varepsilon^4)$ in a sufficiently large dimension. The explicit dimension bound specifies an ambient dimension sufficient for this conclusion at each parallel query budget $P$.

\section{Function-Value Search in Fixed Dimension}
\label{sec:fixed-dimension}

The preceding section established a linear dependence of complexity on the initial objective gap when the dimension is allowed to grow with the problem parameters. We now fix the dimension and examine whether progressively reducing the search region can weaken this dependence. We give a deterministic algorithm that uses only function values and whose query bound depends on the initial objective gap through a power of a logarithm.

The key to reducing the search region is to determine which parts can be discarded. For a nonconvex function, the minimizer over an arbitrarily chosen smaller box may lie on its boundary and need not satisfy the stationarity condition for the unconstrained problem. We therefore maintain a condition on boundary function values that ensures the existence of a point with a small subgradient in the interior of the retained region. Once the region is sufficiently small, the reference point maintained by the algorithm satisfies the Moreau envelope stationarity condition.

Throughout this section, let $d\ge2$, $0<\varepsilon<G$, and $\rho,\Delta>0$. Let $f:\mathbb R^d\to\mathbb R$ be globally $G$-Lipschitz and $\rho$-weakly convex, and let the initial point $x_0$ satisfy $f(x_0)-\inf f\le\Delta$. Write $\Phi:=f_{1/(2\rho)}$.

\subsection{A Boundary Condition for Retaining Approximate Stationary Points}

Let $B$ be a closed box with positive side lengths, and let $x\in\operatorname{int}B$ be a reference point. For $\omega\ge0$, consider the boundary condition
\[
f(y)\ge f(x)-\omega\|y-x\|,~~ y\in\partial B,
\]
where $\partial B$ denotes the boundary of the box. This condition limits the decrease in function value at boundary points relative to the reference point. It ensures that the auxiliary function $y\mapsto f(y)+\omega\|y-x\|$ has boundary values no smaller than its value at $x$, and hence has an interior minimizer in the box.

\begin{lemma}[Boundary condition and stationarity guarantee]
\label{lem:box}
If the boundary condition holds, then there exist $z\in\operatorname{int}B$ and $g\in\partial f(z)$ such that $\|g\|\le\omega$. Moreover,
\[
\|\nabla\Phi(x)\|\le2\omega+2\rho\,\operatorname{diam}B,
\]
where $\operatorname{diam}B:=\sup_{u,v\in B}\|u-v\|$ is the diameter of the box.
\end{lemma}

\begin{proof}
Minimize $f(y)+\omega\|y-x\|$ over $B$. If its minimum is less than $f(x)$, the boundary condition implies that every minimizer lies in the interior. If its minimum equals $f(x)$, then $x$ itself is an interior minimizer. Thus there is always an interior minimizer $z$ satisfying $0\in\partial f(z)+\omega\,\partial\|\cdot-x\|(z)$. Since every subgradient of the norm function has norm at most one, there exists $g\in\partial f(z)$ with $\|g\|\le\omega$.

For the envelope parameter $1/(2\rho)$, weak convexity gives
\[
\|\nabla\Phi(z)\|\le2\|g\|,~~
\|\nabla\Phi(u)-\nabla\Phi(v)\|\le2\rho\|u-v\|.
\]
The conclusion follows because $x,z\in B$. Derivations of these two envelope estimates are given in Appendix~\ref{app:moreau}.
\end{proof}

The lemma specifies both the condition to preserve during region reduction and the stopping rule: maintain the boundary condition, and stop once $\omega\le\varepsilon/4$ and $\operatorname{diam}B\le\varepsilon/(4\rho)$. The reference point $x$ can then be returned directly. The interior point $z$ is used only to prove the stationarity guarantee; the algorithm need only maintain a reference point whose function value is known.

\subsection{Reducing a Box with Finitely Many Queries}

We next describe one reduction step. Its inputs are a box $B$, an interior reference point $x$, a parameter $\omega$ satisfying the boundary condition, and an allowed parameter increment $\alpha>0$. The goal is to shorten a longest side and find a new reference point $x'\in\operatorname{int}B'$ such that the new box satisfies the boundary condition with parameter $\omega+\alpha$.

\paragraph{Finite sampling and error control.}
A reduction introduces a new boundary cross-section, on which the algorithm can query only finitely many points. Suppose every point on the cross-section lies within distance $\delta$ of a sampled point, and every sampled point $z$ satisfies $f(z)\ge f(x')-\omega\|z-x'\|$. Lipschitz continuity then gives
\[
f(y)\ge f(x')-\omega\|y-x'\|-(G+\omega)\delta
\]
for every point $y$ on the cross-section. To ensure the boundary condition with parameter $\omega+\alpha$ over the entire cross-section, it therefore suffices to have $(G+\omega)\delta\le\alpha\,\operatorname{dist}(x',F)$, where $F$ is the new boundary cross-section and $\operatorname{dist}(x',F):=\inf_{y\in F}\|x'-y\|$.

This relation shows that the sampling accuracy and the distance from the reference point to the new boundary must be chosen together. If a better point found on a cross-section is selected as the new reference point and that same cross-section is used as the new boundary, their distance is zero, so the sampling error cannot be absorbed in this way. We therefore use two interior cross-sections: when the new reference point is selected on one, the other becomes the boundary. This reduction using two cross-sections follows the gradient flow trapping framework of \citet{BubeckMikulincer2020} and \citet{HollenderZampetakis2025}.

\paragraph{Cross-sections and sampling points.}
Choose a longest side of the box, and suppose its coordinate interval is $[b,b+s]$ in coordinate $k$. Take cross-sections at the two trisection points,
\[
F_j:=\{y\in B:y_k=b+js/3\},~~ j=1,2.
\]
The update rule below ensures that the new reference point is at distance at least $s/6$ from the new boundary. Accordingly, set $\delta:=\alpha s/[6(G+\omega)]$. Construct a finite grid on each cross-section so that every point on the cross-section lies within distance $\delta$ of a grid point. This can be done by dividing each free coordinate interval into subintervals of length at most $\delta/\sqrt{d-1}$ and taking all grid vertices.

Let $S$ be the union of the two grids. Query $f(z)$ for every $z\in S$ and define
\[
S^*:=\{z\in S:f(z)<f(x)-\omega\|z-x\|\}.
\]
These points provide sufficient decrease relative to the current reference point. The new reference point and retained region depend on whether $S^*$ is empty.

\paragraph{Updating the reference point and the box.}
\begin{itemize}
\item If $S^*=\varnothing$, retain $x'=x$. If $x_k\ge b+s/2$, retain the interval $[b+s/3,b+s]$; otherwise, retain $[b,b+2s/3]$.
\item If $S^*\ne\varnothing$, choose a point $z^*$ of minimum function value in $S^*$ and set $x':=z^*$, breaking ties by a fixed rule. If $z^*\in F_1$, retain $[b,b+2s/3]$; if $z^*\in F_2$, retain $[b+s/3,b+s]$.
\end{itemize}
Leave all other coordinate intervals unchanged and denote the resulting box by $B'$. Both updates shorten the selected side by a factor of $2/3$.

When the reference point is unchanged, the update uses the farther cross-section as the new boundary, at distance at least $s/6$. When the reference point changes, the other cross-section becomes the new boundary, at distance $s/3$. Moreover, the strict decrease condition defining $S^*$ excludes points on the original boundary, which satisfies the opposite non-strict inequality. Thus the new reference point always lies in the interior of $B'$.

\paragraph{Preserving the boundary condition.}
The boundary of the new box consists of the retained part of the original boundary and one new cross-section. We verify the condition on these two parts separately.

For a point $y$ on the original boundary, the original condition applies directly if the reference point is unchanged. If the new reference point is $z^*$, the decrease condition and the triangle inequality give
\[
\begin{aligned}
f(y)&\ge f(x)-\omega\|y-x\|\\
&>f(z^*)+\omega\|z^*-x\|-\omega\|y-x\|\\
&\ge f(z^*)-\omega\|y-z^*\|.
\end{aligned}
\]
Hence the retained part of the original boundary still satisfies the condition with parameter $\omega$ after the reference point is updated.

For every grid point $z$ on the new cross-section, we likewise have $f(z)\ge f(x')-\omega\|z-x'\|$. If the reference point is unchanged, this follows from $S^*=\varnothing$. Otherwise, for $z\in S^*$, use the minimality of $f(z^*)$ over $S^*$; for $z\notin S^*$, use the same triangle inequality as above.

Finally, for any point $y$ on the new cross-section, choose a grid point $z$ with $\|y-z\|\le\delta$. Then
\[
\begin{aligned}
f(y)&\ge f(z)-G\delta\\
&\ge f(x')-\omega\|y-x'\|-(G+\omega)\delta\\
&\ge f(x')-(\omega+\alpha)\|y-x'\|.
\end{aligned}
\]
The last step uses $(G+\omega)\delta=\alpha s/6$ and $\|y-x'\|\ge s/6$.

Thus a reduction step both shrinks the box and preserves the boundary condition with parameter $\omega+\alpha$. It uses only function values on two finite grids.

\subsection{The Complete Algorithm and Its Complexity}

We now combine the reduction steps into a complete algorithm. The initial objective gap determines the size of the initial box. The required reduction in size then determines the number of steps and the parameter increment allowed at each step.

\paragraph{Initialization and stopping rule.}
Set $R_{\mathrm{init}}:=8\Delta/\varepsilon$, take
\[
B_0:=x_0+[-R_{\mathrm{init}},R_{\mathrm{init}}]^d,~~
\omega_0:=\varepsilon/8,
\]
and query $f(x_0)$. Every $y\in\partial B_0$ satisfies $\|y-x_0\|\ge R_{\mathrm{init}}$, so
\[
f(y)\ge\inf f\ge f(x_0)-\Delta
\ge f(x_0)-\omega_0\|y-x_0\|.
\]
Thus the initial box satisfies the required boundary condition.

By Lemma~\ref{lem:box}, as long as the boundary parameter remains at most $\varepsilon/4$, the algorithm may stop when the box diameter is at most $\varepsilon/(4\rho)$. Accordingly, set the stopping threshold for the longest side to $\varepsilon/(4\rho\sqrt d)$.

\paragraph{Reduction budget and error allocation.}
Each reduction step shortens a longest side by a factor of $2/3$. After at most $d$ steps, the longest side is at most $2/3$ of its previous length: every side exceeding this threshold is selected before any shorter side, and each such side needs to be reduced only once.

The initial longest side has length $16\Delta/\varepsilon$, whose ratio to the stopping threshold is $64\sqrt d\,\rho\Delta/\varepsilon^2$. We may therefore set the reduction budget in advance as
\[
T:=\max\left\{1,\;
d\left\lceil\log_{3/2}\!\left(
\max\left\{1,\frac{64\sqrt d\,\rho\Delta}{\varepsilon^2}\right\}
\right)\right\rceil\right\}.
\]
Set $\alpha:=\varepsilon/(8T)$. Here $T$ counts reduction steps; one reduction step may require multiple parallel query rounds.

Starting from $(B_0,x_0,\omega_0)$, the algorithm repeatedly applies the reduction step from the preceding subsection, increasing the boundary parameter by $\alpha$ at each step. Once the longest side reaches the stopping threshold, it returns the current reference point. All ties are resolved by fixed rules, so the algorithm is deterministic.

\begin{theorem}[Function-value search bound in fixed dimension]
\label{thm:fixed-dimensional}
Let $T$ be defined above, and set $M:=\bigl(2+60\sqrt d\,(G/\varepsilon)T\bigr)^{d-1}$. The algorithm returns a point $\hat x$ satisfying $\|\nabla\Phi(\hat x)\|\le\varepsilon$ using at most $1+2TM$ function-value queries. If at most $P$ parallel queries are allowed per round, its round complexity is at most $1+T\lceil2M/P\rceil$.
\end{theorem}

\begin{proof}
The reduction property of the longest side implies that the algorithm performs at most $T$ reduction steps. The preceding subsection ensures that the boundary condition is preserved, with parameter $\omega_t=\varepsilon/8+t\alpha$ after $t$ steps. Hence $\omega_t\le\varepsilon/4$. At termination, the box diameter is at most $\varepsilon/(4\rho)$, and Lemma~\ref{lem:box} gives
\[
\|\nabla\Phi(\hat x)\|
\le2\omega_t+2\rho\,\operatorname{diam}B_t\le\varepsilon.
\]

We next count the queries in each reduction step. Let $s$ be the current longest side length. Each cross-section has $d-1$ free coordinate intervals, all of length at most $s$. Under the grid construction above, the number of points on each cross-section is at most
\[
\left(2+\frac{s\sqrt{d-1}}{\delta}\right)^{d-1}
\le\left(2+\frac{6(G+\omega)\sqrt d}{\alpha}\right)^{d-1}
\le M.
\]
The last inequality uses $\omega\le\varepsilon/4<G/4$ and $\alpha=\varepsilon/(8T)$. Each reduction step queries two cross-sections. Including the initial query, the total number of queries is at most $1+2TM$.

All grid locations within a reduction step are determined by the current box and parameters, independently of the replies to the queries in that step. These queries can therefore be submitted in batches of at most $P$ points, requiring at most $\lceil2M/P\rceil$ rounds per reduction step. Including the initial query yields the stated round bound.
\end{proof}

To express the parameter dependence, write $\Lambda:=1+\log(1+\rho\Delta/\varepsilon^2)$. For every fixed dimension $d$, there is a constant $C_d>0$ depending only on $d$ such that the total number of queries is at most
\[
C_d\left(\frac{G}{\varepsilon}\right)^{d-1}\Lambda^d,
\]
and the number of parallel rounds is at most
\[
C_d\left[\Lambda+
\frac1P\left(\frac{G}{\varepsilon}\right)^{d-1}\Lambda^d\right].
\]
The algorithm uses at most $T=O_d(\Lambda)$ reduction steps. Because the parameter increment is $\alpha=\varepsilon/(8T)$, the grid bound per cross-section is $O_d((G/\varepsilon)^{d-1}T^{d-1})$. Combining the number of steps with this sampling cost gives the factor $\Lambda^d$ in the total query bound. When $P$ accommodates all grid points in a reduction step, that step requires only one round.

The initial objective gap determines the size of the starting box and therefore affects the query bound only through a polylogarithmic factor. The factor $(G/\varepsilon)^{d-1}$ captures the cost of sampling the cutting surfaces, explaining why the benefit of this search method must be assessed together with its dimension dependence.

\section{Conclusion}
\label{sec:conclusion}

Over an exponential range of initial objective gaps, we show that the standard subgradient complexity remains optimal in sufficiently high dimensions, even with randomization and parallel queries. The fixed-dimensional function-value search algorithm reduces the dependence on the initial objective gap to a power of its logarithm, showing that dimension is an important factor in understanding optimization complexity for large initial gaps.

An open question is whether the optimal round complexity remains proportional to the initial objective gap beyond the exponential range covered here, when the dimension is allowed to grow with the problem parameters. Answering this question requires either hard functions that preserve the difficulty of finding approximate stationary points at larger gaps or an algorithmic upper bound with weaker gap dependence that applies in arbitrary dimensions. The fixed-dimensional search result also shows that, if the linear lower bound extends further, the dimension of the corresponding hard instances must grow with the initial objective gap.

\bibliographystyle{icml2026}
\bibliography{references}

\clearpage
\onecolumn
\setlength{\parskip}{2pt plus 1pt minus 1pt}
\setlength{\abovedisplayskip}{5pt plus 1pt minus 1pt}
\setlength{\belowdisplayskip}{5pt plus 1pt minus 1pt}
\setlength{\abovedisplayshortskip}{2pt plus 1pt}
\setlength{\belowdisplayshortskip}{3pt plus 1pt minus 1pt}
\appendix
\numberwithin{lemma}{section}
\numberwithin{proposition}{section}
\renewcommand{\theHlemma}{\thesection.\arabic{lemma}}
\renewcommand{\theHproposition}{\thesection.\arabic{proposition}}

\Needspace{8\baselineskip}
\section{Properties of the Base Function}
\label{app:base}

The appendices provide auxiliary results used in Sections~\ref{sec:construction}--\ref{sec:fixed-dimension}. We retain the notation of the main text and use Euclidean norms throughout. For a finite-valued $\mu$-weakly convex function $F$, we use the subdifferential $\partial F(x):=\partial_{\mathrm{cvx}}(F+\frac\mu2\|\cdot\|^2)(x)-\mu x$, where $\partial_{\mathrm{cvx}}$ is the convex subdifferential. The subdifferential formulas for maxima and sums below follow from the corresponding convex rules after adding a common quadratic term that makes the functions convex.

This appendix proves Lemma~\ref{lem:base}. We first give a representation suited to analyzing weak convexity and subgradients, then establish the minimum value, the subgradient lower bound, and exact coordinate locality.

\subsection{A Maximum Representation and Function Parameters}
\label{subsec:app-base-representation}

Define $\mathcal L:=\{\lambda\in\R^m:\lambda\ge0,\ \|\lambda\|\le1\}$ and set $\lambda_{m+1}:=0$. Since $\|[s]_+\|=\max_{\lambda\in\mathcal L}\langle\lambda,s\rangle$, we have $h(u)=\max_{\lambda\in\mathcal L}L_\lambda(u)$, where
\[
L_\lambda(u):=\frac2N\left[
\sum_{r=1}^m\lambda_r\phi(u^{(r)})
-\sum_{r=1}^m(1-\lambda_{r+1})\psi(u^{(r)})
+\lambda_1-\frac54\sum_{r=1}^m\lambda_r
\right].
\]
Here, $L_\lambda$ represents the base function and is distinct from the connecting terms $H_i$ in the main text.

The function $q$ satisfies $0\le q\le1$ and $0\le q'\le3/2$, and $q'$ has Lipschitz constant $6$. Since $[\nabla\psi(v)]_j=\frac14q'(\frac N4(v_j-2a))$, we have $\|\nabla\psi(v)\|\le3\sqrt N/8$, and $\nabla\psi$ has Lipschitz constant at most $3N/8$. The function $\phi$ is convex, and its subgradients are convex combinations of the gradients of its active affine branches. These gradients are the zero vector or $-(N/8)e_j$, where $e_j$ is the $j$th standard basis vector. Thus, $\phi$ has Lipschitz constant at most $N/8$, and all its subgradients are coordinatewise nonpositive.

For fixed $\lambda\in\mathcal L$, the coefficients of the $\phi$ terms are nonnegative. The $\psi$ terms act on disjoint coordinate blocks, and $0\le1-\lambda_{r+1}\le1$, so the smooth nonconvex part of $L_\lambda$ has a gradient with Lipschitz constant at most $3/4$. Hence, each $L_\lambda$ is $3/4$-weakly convex, and taking the maximum over $\lambda$ preserves this weak convexity parameter.

Bounding the Lipschitz constants of the two parts separately gives
\[
\Lip(h)\le\frac14+\frac34\sqrt{\frac mN}
\le\frac{2+\sqrt3}{8}<\frac12.
\]
Each $L_\lambda$, and therefore $h$, is coordinatewise nonincreasing. The following subdifferential representation also shows directly that every subgradient is coordinatewise nonpositive.

Write $\mathcal L(u):=\operatorname*{argmax}_{\lambda\in\mathcal L}L_\lambda(u)$. Since $L_\lambda+(3/8)\|\cdot\|^2$ is convex, the subdifferential rule for a maximum implies that every $g\in\partial h(u)$ is a convex combination of block vectors of the form
\[
g_\lambda^{(r)}
=\frac2N\left[
\lambda_rv_r-(1-\lambda_{r+1})\nabla\psi(u^{(r)})
\right],
~~
\lambda\in\mathcal L(u),~~ v_r\in\partial\phi(u^{(r)}).
\]
Both terms are coordinatewise nonpositive. In particular, if $[\sigma(u)]_+\ne0$, the unique active coefficient vector is $\lambda=[\sigma(u)]_+/\|[\sigma(u)]_+\|$, and every subgradient itself admits the displayed block representation.

\subsection{Minimum Value and Subgradient Lower Bound}

Since $0\le\theta_r\le1$, we have $h(u)\ge-2m/N=-R_0$. If all coordinates equal $17/(2N)$, then each block satisfies $\psi=1$ and $\phi=0$, giving $h(u)=-R_0$. Thus, this lower bound is attained.

If $h(u)=-R_0$, then necessarily $\theta_r=1$ and $\sigma_r\le0$ for every $r$. Together with $\theta_0=1$, this gives $\phi(u^{(r)})\le1/4$ for each block, and hence
\[
u_j^{(r)}\ge\frac8N\left(c_j-\frac14\right)\ge\frac6N.
\]
At the origin, every $\theta_r=0$ and $\phi(0)=c_1=17/16-1/(16N)$. Only $\sigma_1$ is positive, so $h(0)=(2/N)(13/16-1/(16N))=h_0$.

We next prove the subgradient lower bound away from the minimum. If every $\sigma_r\le0$, then $\theta_0=1$ implies that $\phi\le1/4$ in the first block, so all coordinates in that block are at least $6/N$. Since $6/N\ge4/N+2a$, we have $\theta_1=1$. Repeating this argument block by block gives $\theta_r=1$ for every $r$, and hence $h(u)=-R_0$. Therefore, $h(u)>-R_0$ implies $[\sigma(u)]_+\ne0$.

The active coefficient vector $\lambda$ is then unique and satisfies $\|\lambda\|=1$. If $\lambda_r>0$, then $\sigma_r>0$, so $\phi(u^{(r)})>1/4$. The zero branch of $\phi$ is inactive, and every $v_r\in\partial\phi(u^{(r)})$ has the form $v_r=-(N/8)p_r$, where $p_r\ge0$ and $\sum_j(p_r)_j=1$. Consequently, $\|v_r\|\ge\sqrt N/8$.

The two terms in the subgradient representation have the same sign in each coordinate. Thus, for every $g\in\partial h(u)$,
\[
\|g\|^2
\ge\frac4{N^2}\sum_{r:\lambda_r>0}\lambda_r^2\|v_r\|^2
\ge\frac1{16N}\sum_{r=1}^m\lambda_r^2
=\frac1{16N}.
\]
This proves $\|g\|\ge1/(4\sqrt N)$.

\subsection{Exact Coordinate Locality}

Fix $0\le t\le J+N-1$. To establish locality of both function values and the entire subdifferential, consider the open set
\[
\Omega_t:=\left\{u:\ |u_j^{(r)}|<\frac{3a}{2}
\text{ whenever }\ell(r,j)\ge t\right\}.
\]
The coordinate condition in Lemma~\ref{lem:base} ensures that $u,Q_tu\in\Omega_t$. We show that $h=h\circ Q_t$ throughout $\Omega_t$.

Every coordinate deleted by $Q_t$ is less than $2a$, so the corresponding value and derivative of $q$ are zero. Setting these coordinates to zero therefore leaves every $\theta_r$ unchanged.

For block $r$, let $k:=t-(r-1)\ell_0+1$. If $k\ge N$, the entire block is retained. If $1\le k<N$, the first $k$ coordinates are retained, and coordinate $k$ and all subsequent coordinates satisfy the restriction defining $\Omega_t$. For every $j>k$,
\[
\left(c_k-\frac N8u_k^{(r)}\right)
-\left(c_j-\frac N8u_j^{(r)}\right)
>\frac{j-k}{16N}-\frac{3Na}{8}
\ge\frac1{64N}>0.
\]
Thus, every affine branch corresponding to a deleted coordinate is strictly below the branch for retained coordinate $k$. The same comparison holds at $Q_tu$, so the value of $\phi$ on this block is unchanged.

If $k\le0$, the entire block is deleted, and $r\ge2$. This block satisfies $\phi(u^{(r)})\le c_1+3Na/16$. In the preceding block, at most $\ell_0-1$ coordinates are unrestricted by the small-coordinate condition; all other coordinates contribute zero to $\psi$. Hence, $\theta_{r-1}\le(\ell_0-1)/N\le3/16-1/N$, and
\[
\sigma_r(u)
\le c_1+\frac{3Na}{16}+\frac{\ell_0-1}{N}-\frac54
\le-\frac{133}{128N}<0.
\]
The same bound holds at $Q_tu$. Thus, although $\phi$ may change on these blocks, the corresponding positive part of $\sigma_r$ remains zero and does not affect $h$.

We have proved $h=h\circ Q_t$ on $\Omega_t$. In neighborhoods of $u$ and $Q_tu$, the function $h$ is therefore the same function of the retained coordinates alone. Its subdifferentials agree on the retained coordinates and vanish on all other coordinates. This proves
\[
h(u)=h(Q_tu),~~ \partial h(u)=\partial h(Q_tu),
\]
and the support restriction in Lemma~\ref{lem:base}. The identity on this open set also supplies the strict margin used in the locality proof for the combined function.

\Needspace{8\baselineskip}
\section{An Inner-Product Estimate for the Radial Extension}
\label{app:inner-product}

We prove the inner-product estimate used in Section~\ref{sec:rounds}.

\begin{proposition}
\label{prop:inner-product}
For every $z\in\R^{d_K}$ and $g\in\partial F_K(z)$, we have
\[
\langle g,z\rangle\ge F_K(z)-(R_K+1).
\]
\end{proposition}

\begin{proof}
We treat the base function, connecting terms, and penalty separately, and then take convex combinations over active branches.

For every $x\in\R^N$ and $w\in\partial\phi(x)$, the intercept bound for the active affine branches gives $\phi(x)-\langle w,x\rangle\le17/16$. Set $t_j:=N(x_j-2a)/4$ and $\eta:=Na/2=1/(16N)$. Then
\[
\langle\nabla\psi(x),x\rangle-\psi(x)
=\frac1N\sum_{j=1}^N\bigl[(t_j+\eta)q'(t_j)-q(t_j)\bigr].
\]
For $0\le t\le1$, we have $tq'(t)-q(t)=3t^2-4t^3\le1/4$ and $q'(t)\le3/2$. For $t\le0$ and $t\ge1$, the bracketed expression is zero and $-1$, respectively. Hence $\langle\nabla\psi(x),x\rangle-\psi(x)\le1/4+3/(32N)<1/2$.

Using the active subgradient representation in Appendix~\ref{app:base}, for an active coefficient vector $\lambda$ and a corresponding subgradient $v$, we obtain
\[
\begin{aligned}
h(u)-\langle v,u\rangle
&\le\frac2N\left[
-\frac3{16}\sum_{r=1}^m\lambda_r+\lambda_1
+\frac12\sum_{r=1}^m(1-\lambda_{r+1})
\right]\\
&\le\frac2N\left(1+\frac m2\right)
\le R_0.
\end{aligned}
\]
The last step uses $m\ge10$. The estimate is preserved under convex combinations and therefore holds for every $v\in\partial h(u)$.

Next, fix $0\le i\le K-2$ and write $n_i:=K-1-i$. When $r_i(z)>0$, the chain rule gives
\[
\langle\nabla H_i(z),z\rangle-H_i(z)
=r_i\chi'(r_i)-\chi(r_i)
+s_\star\frac{\chi'(r_i)}{r_i}
\sum_{j=i}^{K-2}(s_j-s_\star)_+.
\]
Using $r\chi'(r)-\chi(r)\le b$, $\chi'(r)\le\gamma$, and the Cauchy--Schwarz inequality, we obtain
\[
\langle\nabla H_i(z),z\rangle-H_i(z)
\le b+\gamma\sqrt{\frac{n_i}{N}}
\le n_i+1.
\]
Here we used $b=5/32<1$, $\gamma=1/8<1$, and $n_i\ge1$. If $r_i(z)=0$, then $H_i(z)=0$ and $\nabla H_i(z)=0$, so the estimate still holds. The last branch has $H_{K-1}\equiv0$.

Consequently, every branch subgradient $b_i\in\partial B_i(z)$ satisfies
\[
B_i(z)-\langle b_i,z\rangle
\le R_0-i+(K-i)
\le R_0+K=R_K+1,
\]
where the last branch is handled directly using $H_{K-1}\equiv0$. Every $c\in\partial C_K(z)$ is a convex combination of subgradients of active branches, all of which have function value $C_K(z)$. Thus $C_K(z)-\langle c,z\rangle\le R_K+1$.

Finally, $\pi$ is convex and $\pi(0)=0$, so every $w\in\partial\pi(z)$ satisfies $\langle w,z\rangle\ge\pi(z)$. Writing $g\in\partial F_K(z)$ as $g=c+w$ gives
\[
\langle g,z\rangle
\ge C_K(z)-(R_K+1)+\pi(z)
=F_K(z)-(R_K+1).
\]
\end{proof}

Together with $F_K(z)\ge-R_K$, this also yields $\langle g,z\rangle\ge-(2R_K+1)$, the bound used to control the angle with the radial gradient in the main text.

\Needspace{8\baselineskip}
\section{Random Projection Bounds for Adaptive Queries}
\label{app:projection}

We prove the spherical projection bound used in Section~\ref{sec:rounds} and explain its application to adaptive queries and the final output in the auxiliary execution.

\begin{lemma}[Spherical projection bound]
\label{lem:spherical}
Let $L\subseteq\R^D$ be a linear subspace of dimension $n\ge1$, and let $u$ be uniformly distributed on its unit sphere. For any fixed vector $x$ and constants $B,a>0$, if $\|x\|\le B$, then
\[
\Pr\bigl(|\langle u,x\rangle|>a\bigr)
\le2\exp\!\left(-\frac{na^2}{2B^2}\right).
\]
\end{lemma}

\begin{proof}
Let $v$ be the orthogonal projection of $x$ onto $L$. The claim is immediate if $v=0$. Otherwise, rotational invariance implies that $\langle u,x\rangle$ has the same distribution as $\|v\|\vartheta_1$, where $\vartheta$ is uniform on the unit sphere in $\R^n$.

Take a standard Gaussian vector $Z\in\R^n$ and write $Z=R\vartheta$, where $R:=\|Z\|$ is independent of $\vartheta$. Gaussian integration gives $\E Z_1^{2k}=(2k-1)!!$ and $\E R^{2k}=n(n+2)\cdots(n+2k-2)$. Hence, for every integer $k\ge1$,
\[
\E\vartheta_1^{2k}
=\frac{(2k-1)!!}{n(n+2)\cdots(n+2k-2)}
\le\frac{(2k-1)!!}{n^k},
\]
where $(2k-1)!!:=1\cdot3\cdots(2k-1)$. By symmetry, all odd moments vanish. Thus, for every $s\in\R$,
\[
\E e^{s\vartheta_1}
\le\sum_{k=0}^\infty\frac{s^{2k}}{2^kk!n^k}
=\exp\!\left(\frac{s^2}{2n}\right).
\]
Applying Markov's inequality to the exponential gives
\[
\Pr(\|v\|\vartheta_1>a)
\le\inf_{s>0}\exp\!\left(-sa+\frac{s^2\|v\|^2}{2n}\right)
=\exp\!\left(-\frac{na^2}{2\|v\|^2}\right).
\]
The same estimate applies to the negative tail. The claim follows from $\|v\|\le\|x\|\le B$.
\end{proof}

Retain the notation of Section~\ref{sec:rounds}, let $I_t:=\{j:\ell_j<t\}$, and write $L_t:=\operatorname{span}\{u_j:j\in I_t\}^{\perp}$. The information $\mathscr F_t$ is generated by the internal seed $\xi$ and these revealed columns. Conditional on $\mathscr F_t$, every query point in round $t$ of the auxiliary execution is fixed.

Conditional on $\mathscr F_t$, each $u_j$ with $j\notin I_t$ is uniformly distributed on the unit sphere of $L_t$, and $\dim L_t=D-|I_t|\ge D-d_K$. This uses only the conditional marginal distribution of each column; the unrevealed columns need not be independent. Thus, for every auxiliary query point $x$ and every $\ell_j\ge t$, Lemma~\ref{lem:spherical} gives
\[
\Pr\!\left(\|x\|\le B,\ |\langle u_j,x\rangle|>a
\,\middle|\,\mathscr F_t\right)
\le2\exp\!\left(-\frac{(D-d_K-2)a^2}{2B^2}\right).
\]
We have relaxed the bound to the form used in the main text, whose dimension condition ensures $D>d_K+2$. If the query point fixed by the conditioning lies outside the ball, the event on the left is empty.

Taking expectations of the conditional probability yields the corresponding unconditional bound. The auxiliary execution produces at most $PT$ query points, and its final output is also fixed conditional on $\mathscr F_T$, so the same estimate applies to it. If an algorithm stops early, its remaining queries may be padded with the origin while its output is kept unchanged. For each point, there are at most $d_K$ unrevealed directions to consider. A union bound therefore shows that all corresponding projection restrictions inside the ball hold simultaneously with probability at least
\[
1-2d_K(PT+1)
\exp\!\left(-\frac{(D-d_K-2)a^2}{2B^2}\right).
\]
Under the dimension condition in Proposition~\ref{prop:normalized}, this probability is at least $1-\delta$. The count includes the final output, whether or not it has been queried.

\Needspace{8\baselineskip}
\section{Gradient Estimates for the Moreau Envelope}
\label{app:moreau}

We prove the two estimates used in Section~\ref{sec:fixed-dimension}. Let $f:\R^d\to\R$ be $\rho$-weakly convex and globally Lipschitz, write $\Phi:=f_{1/(2\rho)}$, and let $\mathsf P(x)$ denote the unique minimizer of $\min_y\{f(y)+\rho\|y-x\|^2\}$.

The objective of this subproblem is $\rho$-strongly convex and tends to infinity as $\|y\|$ tends to infinity, so its minimizer exists and is unique. Its optimality condition and the envelope gradient formula give
\[
2\rho(x-\mathsf P(x))\in\partial f(\mathsf P(x)),
~~
\nabla\Phi(x)=2\rho(x-\mathsf P(x)).
\]
Moreover, monotonicity of the subdifferential of the convex function $f+(\rho/2)\|\cdot\|^2$ implies that, for every $g\in\partial f(x)$ and $h\in\partial f(y)$,
\[
\langle g-h,x-y\rangle\ge-\rho\|x-y\|^2.
\]

\begin{lemma}[Envelope gradient and subgradients at the same point]
\label{lem:envelope-subgradient}
For every $x$ and $g\in\partial f(x)$, we have $\|\nabla\Phi(x)\|\le2\|g\|$.
\end{lemma}

\begin{proof}
Apply the preceding subdifferential inequality at $x$ and $\mathsf P(x)$ and rearrange to obtain
\[
\rho\|x-\mathsf P(x)\|^2
\le\langle g,x-\mathsf P(x)\rangle
\le\|g\|\|x-\mathsf P(x)\|.
\]
The claim is immediate if $x=\mathsf P(x)$. Otherwise, cancel one factor of $\|x-\mathsf P(x)\|$ and use the envelope gradient formula.
\end{proof}

\begin{lemma}[Lipschitz continuity of the envelope gradient]
\label{lem:envelope-lipschitz}
For every $x,y$, we have $\|\nabla\Phi(x)-\nabla\Phi(y)\|\le2\rho\|x-y\|$.
\end{lemma}

\begin{proof}
Write $d_x:=x-y$ and $d_p:=\mathsf P(x)-\mathsf P(y)$. Applying the subdifferential inequality at the two proximal points gives $2\rho\langle d_x-d_p,d_p\rangle\ge-\rho\|d_p\|^2$, or equivalently, $2\langle d_x,d_p\rangle\ge\|d_p\|^2$. Hence
\[
\|d_x-d_p\|^2
=\|d_x\|^2+\|d_p\|^2-2\langle d_x,d_p\rangle
\le\|d_x\|^2.
\]
The envelope gradient formula now gives $\|\nabla\Phi(x)-\nabla\Phi(y)\|=2\rho\|d_x-d_p\|\le2\rho\|x-y\|$.
\end{proof}

The boundary condition in Section~\ref{sec:fixed-dimension} ensures the existence of $z\in\operatorname{int}B$ and $g\in\partial f(z)$ with $\|g\|\le\omega$. The two lemmas therefore yield
\[
\|\nabla\Phi(x)\|
\le\|\nabla\Phi(z)\|+2\rho\|x-z\|
\le2\omega+2\rho\operatorname{diam}B,
\]
which is the stationarity guarantee used in Lemma~\ref{lem:box}.

\end{document}